\documentclass[12pt,bezier]{article}
\usepackage{amssymb}
\usepackage{mathrsfs}
\usepackage{amsfonts}
\usepackage{graphics}
\usepackage{enumerate}
\usepackage{xcolor}
\usepackage{graphicx}
\usepackage{subfig}
\usepackage{float}
\usepackage{amsmath}
\usepackage{amsfonts,amsthm,amssymb}
\newtheorem*{hopping lemma*}{Hopping Lemma}
\newtheorem{lem}{Lemma}
\newtheorem{thm}[lem]{Theorem}

\newtheorem{clm}{Claim}

\begin{document}
\title{ Hamiltonian cycles through two independent edges in 2-connected regular graphs}
\footnotetext[1]{Supported by  NSFC (No. 12371356).}
\footnotetext[1]{Supported by the Major Research Project of Shanxi Province (NO.202202020101006).}
\author{Xia Li$^a$, \quad Weihua Yang$^b$\footnote{Corresponding author. E-mail: ywh222@163.com; yangweihua@tyut.edu.cn
(W.~Yang).}\\
\small $^a$School of Mathematics and Statistics, Taiyuan Normal University, Taiyuan 030031, China\\
\small$^b$Department of Mathematics,  Taiyuan University of Technology,  Taiyuan 030024, China\\}
\maketitle {\flushleft\bf Abstract:} {\small A graph is called edge-Hamiltonian if every edge is contained in a Hamiltonian cycle. A celebrated result of Hao Li (1990) states that a 2-connected, $k$-regular graph $G$ on at most $3k-1$ vertices is edge-Hamiltonian if $\{u,v\}$ is not a vertex cut for each edge $uv$ of $G$. We establish a sharp analogue of Hao Li's theorem for 2-connected, $k$-regular graphs. Specifically, we prove that every 2-connected, $k$-regular graph on at most $2k - 2$ vertices contains a Hamiltonian cycle through any two prescribed independent edges. The bound $2k - 2$ is best possible for every even $k$; indeed, the graph $\frac{k}2K_{2}\vee (k-1)K_{1}$ is extremal.
}


\section{Introduction}
 All graphs mentioned in this paper are finite simple  graphs. For standard graph theory notation and terminology not explained in this paper, we refer the reader to~\cite{B}. Let $G$ be a graph. $|G|$ and $\delta$ denote the number of vertices and the minimum degree of $G$, respectively. A \emph{Hamiltonian path $($cycle$)$} in a graph $G$ is a path (cycle) containing all the vertices of $G$ and a graph with a Hamiltonian cycle is called
\emph{Hamiltonian}. A graph is \emph{Hamilton-connected} when every pair of
distinct vertices is connected by a Hamiltonian path.~A graph $G$ on $n$ vertices is said to be \emph{$l$-path Hamiltonian} if every path of length not exceeding $l$, $1\leq l\leq n-2$, is contained in a Hamiltonian cycle, 1-path Hamiltonian is also called edge-Hamiltonian.

There is a rich body of work devoted to the study of Hamiltonicity in regular graphs under vertex-number constraints; see reference \cite{BH,BK,BVJV,EH,J,KLOS,L,LZ,ZLY,ZLY1} for a detailed account. Among these results, the best known result on the Hamiltonicity of 2-connected $k$-regular graphs is that, with the exception of two non-3-connected graphs, all such graphs on at most $3k + 4$ vertices are Hamiltonian.

One particular classic subarea on Hamiltonian graph theory is about Hamiltonian cycles containing specified elements of a graph. In 1990, Professor Hao Li established the following result, which provides a sufficient condition for the existence of a Hamiltonian cycle passing through a prescribed edge in a 2-connected regular graph and, as a corollary, implies a criterion for a 2-connected regular graph to be 1-path Hamiltonian.

\begin{thm}[\cite{L1}]\label{thm1}
Let $G$ be a $2$-connected, $k$-regular graph on at most $3k-1$ vertices, and let $e_{0}=uv$ be any edge of $G$ such that $\{u, v\}$ is not a vertex cut. Then $G$ has a Hamiltonian cycle containing $e_{0}$.
\end{thm}

In 2023, we initiated a systematic study of 2-path Hamiltonicity in regular graphs and obtained the following result.

\begin{thm}[\cite{LY}]\label{thm2}
Let $G$ be a $2$-connected, $k$-regular graph on at most $2k$ vertices, and let $P=uvz$ be any path of  $G$ such that $\{u, v, z\}$ is not a vertex cut. Then $G$ has a Hamiltonian cycle containing $P$.
\end{thm}

Subsequently, in 2025, we constructed in \cite{LYZZ} an infinite family of graphs demonstrating that the upper bound $2k$ in Theorem~\ref{thm2} is best possible. Moreover, in the same paper, after excluding certain exceptional classes, we refined the bound to $2k + 1$ for 2-connected $k$-regular graphs and to $3k-6$ for 3-connected $k$-regular graphs.

\begin{thm}[\cite{LYZZ}]
Let $G$ be a $2$-connected, $k$-regular graph on $n$ vertices, and let $P=uvz$ be any path of $G$ such that $\{u, v, z\}$ is not a vertex cut. If $G\notin \mathscr{H}$ and $n\leq 2k+1$, then $G$ has a Hamiltonian cycle containing $P$.
\end{thm}

\begin{thm}[\cite{LYZZ}]
Let $G$ be a $3$-connected, $k$-regular graph on $n$ vertices, and let $P=uvz$ be any path of  $G$ such that $\{u, v, z\}$ is not a vertex cut. If $G\notin \mathscr{H}$ and $n\leq 3k-6$, then $G$ has a Hamiltonian cycle containing $P$.
\end{thm}

In this paper, we consider replacing $P_{3}$ with $2K_{2}$ in Theorem~\ref{thm2} and obtain the following result.

\begin{thm}\label{thm3}
Let $G$ be a $2$-connected, $k$-regular graph on at most $2k-2$ vertices, and let $e_{1}=uv$ and $e_{2}=wz$ be two independent edges in $G$. Then $G$ has a Hamiltonian cycle containing $e_{1}$ and $e_{2}$.
\end{thm}

We now present an example to demonstrate that the bound  $2k-2$ in Theorem~\ref{thm3} are optimal. When $k$ is even, consider graph $\frac{k}2K_{2}\vee (k-1)K_{1}$ and let $e_{1}$ and $e_{2}$ be any two edges from $\frac{k}2K_{2}$. It is evident that these two edges are not contained within a Hamiltonian cycle. This can be verified by contracting each of the two edges into a single vertex: the resulting graph is an unbalanced bipartite graph with additional independent edges inserted into the smaller partite set, and therefore it cannot contain a Hamiltonian cycle. Figure 1 illustrates $\frac{k}2K_{2}\vee (k-1)K_{1}$ when $k=4$.

We will use the following theorem.

\begin{thm}[\cite{JLZ}]\label{thm9}
Let $G$ be a connected graph such that for every longest path $P$ in $G$, the sum of the degrees of the end-vertices of $P$ is at least $|P|+1$. Then $G$ is Hamilton-connected.
\end{thm}

\begin{figure}[htbp]
  \centering
  \includegraphics[width=0.3\linewidth]{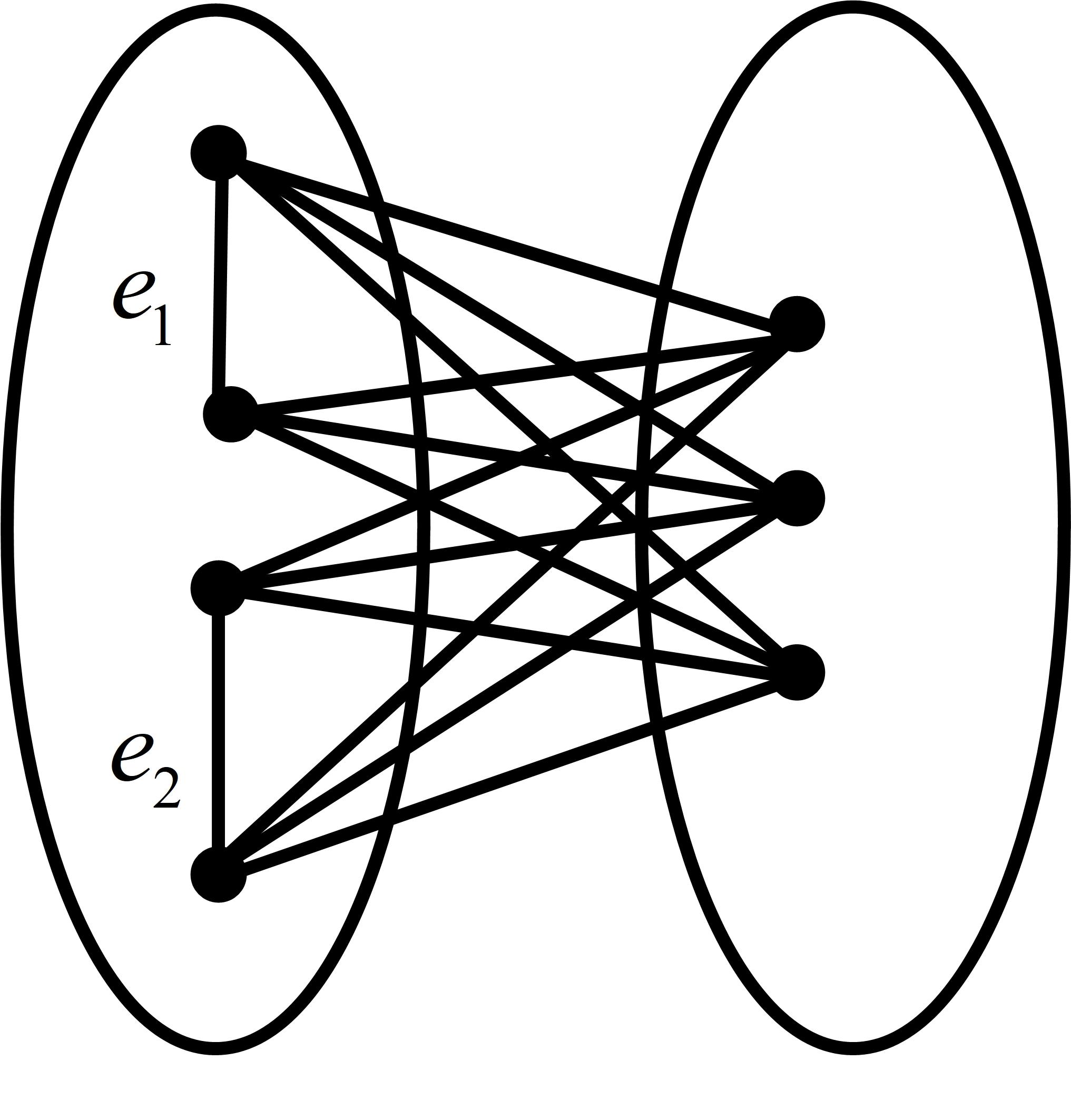}\\
  \caption{$\frac{k}2K_{2}\vee (k-1)K_{1}$ when $k=4$.}
\end{figure}

\section{Proof of Theorem~\ref{thm3}}
We begin by establishing some notation. For $x \in V(G)$ and $S\subseteq V(G)$, $N_{G}(x)$ denotes the neighbors of $x$ in $G$, $N_{G}(S)=\bigcup_{x\in S} N_{G}(x)$ and $d_{G}(x)=|N_{G}(x)|$. For a cycle $C$ in $G$ with a fixed orientation, and any two vertices $x, y$ on $C$, we denote by $x^{+}$ and $x^{-}$ the following vertex and the preceding vertex of $x$ according to the orientation of $C$, respectively. We define the segment $C [x, y]$ to be the set of vertices on $C$ from $x$ to $y$ (including $x$ and $y$) according to the orientation and let $C(x,y) = C[x,y] - \{x,y\}$. Analogously, $C[x,y)$ and $C(x,y]$ are also defined. Let $A$ be a set of vertices of $G$. An $A$-segment is a $C[x, y]$ segment such that $C [x, y] \cap A = \{x,y\}$. We put $x^{+2}=(x^{+})^{+}$ ($x^{-2}=(x^{-})^{-})$ and $x^{+i}=(x^{+(i-1)})^{+}$ ($x^{-i}=(x^{-(i-1)})^{-})$.
For a cycle $C$ and any $A, B\subseteq V(G)$, let $E(A, B)=\{uv\in E(G):u\in A, \ v\in B\}$ and $E(A)=\{uv\in E(G):u, v\in A\}$. Put $e(A, B)=|E(A, B)|$ and $e(A)=|E(A)|$. For convenience, we often use a subgraph $H$ of a graph $G$ to denote its vertex set $V(H)$ if no confusion
arises. For an edge $e$ in $G$, $G-e$ denotes the graph obtained by removing the edge $e$ from $G$.

Obviously, we have \( k \geq 2 \). When \( k = 3 \), \( 4 \leq n \leq 4 \). For a \( 3 \)-regular graph with \( 4 \) vertices, it is \( K_4 \), and thus the Theorem~\ref{thm3} holds. Next, we assume that \( k \geq 4 \).

We first prove the following lemma, which plays a crucial role in the proof of the Theorem~\ref{thm3}.

\begin{lem}\label{lem1}
Let $G$ be a $2$-connected, $k$-regular graph on at most $2k-2$ vertices, and let $e_{1}=uv$ and $e_{2}=wz$ be two independent edges in $G$. If $G-V(e_{1})-V(e_{2})$ is connected, then $G$ has a Hamiltonian cycle containing $e_{1}$ and $e_{2}$.
\end{lem}

\begin{proof}
We first introduce a \emph{subdivision operation} used in the proof of Lemma 7, see Figure 2. We define a new graph $G_{1}$ by inserting two vertices $h_{1}$ and $h_{2}$ on the edges $e_{1}=uv$ and $e_{2}=wz$ respectively. Then we have $G_{1}=(G-\{e_{1}, e_{2}\})\cup\{h_{1}, h_{2}\}\cup\{uh_{1}, h_{1}v, wh_{2}, h_{2}z\}$ and $|V(G_{1})|=n_{1} \leq 2k$. Clearly, it is sufficient to prove that $G_{1}$ is Hamiltonian.
\begin{figure}[H]
  \centering
  \includegraphics[]{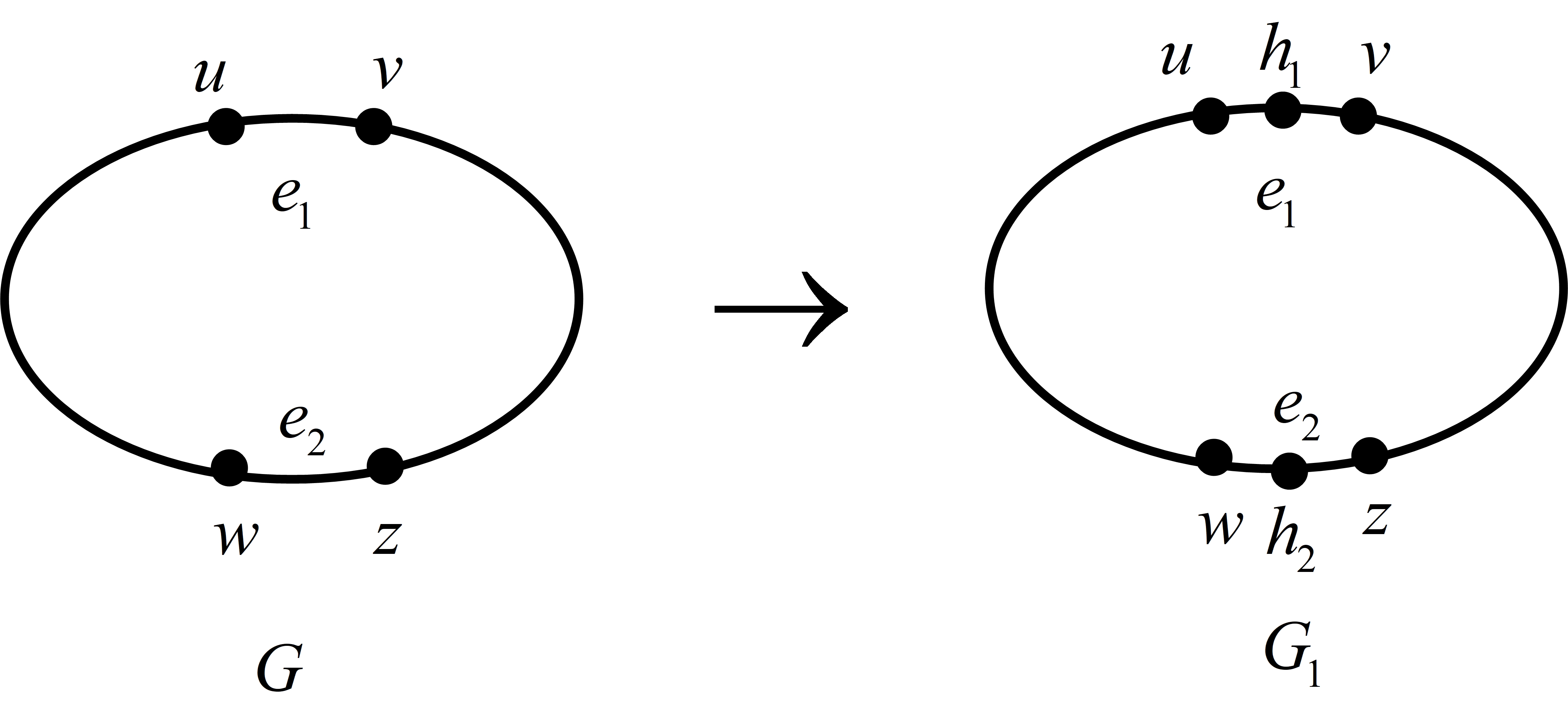}\\
  \caption{Subdivision operation.}
\end{figure}
Suppose that $G_{1}$ is not Hamiltonian. Let $C$ be a longest cycle of $G_{1}$ containing $h_{1}$ and $h_{2}$, such that the number of components of $R=G_{1}-C$ is as small as possible (note that the length of $C$ is the priority condition). By the Theorem~\ref{thm1}, such a cycle must exist. Let $r=|R|$ and $C=c_{1} c_{2}  \ldots  c_{n_{1}-r}$. The subscripts of $c_{i}$ will be reduced modulo $n_{1}-r$ throughout. The component of \( R \) with the maximum number of vertices is denoted as \( R' \).  Let $r'=|R'|$. By the assumption that $G-V(e_{1})-V(e_{2})$ is connected and \( k \geq 4 \), it follows that $|C|=n_{1}-r \geq 7$. Next, we consider the following three cases.

$\bf Case \ 1$. $R$ contains an isolated vertex $v_{0}$.

Since $G$ is a $k$-regular graph, we have $d_{G_{1}}(v_{0})=k$. Since $v_{0}$ is not adjacent to two consecutive vertices on \( C \), we have $|C|\geq2k$. Therefore,~$$2k\geq n_{1}\geq |C|+|R|\geq 2k+1,$$a contradiction.

$\bf Case \  2. $ $2\leq |V(R')|\leq k-3$.

This case implies that \( k \geq 5 \). For a path $Q = {q_1} {q_2}  \ldots  {q_g}, g \geq 2$, in $R'$, let $t(Q)$ denote the number of $C[c_{i}, c_{j}]$  such that $c_{i}$ is joined to one of $q_{1}$ and $q_{g}$, $c_{j}$ is joined to the other, and $e(\left\{ {{q_1}, {q_g}} \right\}, \{{c_{i + 1}}, {c_{i + 2}},  \ldots , {c_{j - 1}}\}) = 0$.
%We say that $Q$ satisfies the condition $(*)$ if $t(Q)\geq 2$,  ${N_{C}}(\left\{ {{q_1}, {q_g}} \right\}) \not\subset\left\{ {u, v, w, z} \right\}$ and there is a  $C[c_{i}, c_{j}]$ such that $u, v, w, z, {h_1}\ $and$ \ {h_2} \notin \left\{ {{c_{i + 1}}, {c_{i + 2}},  \ldots , {c_{j - 1}}} \right\}$.
We first prove a claim.

\begin{clm}\label{lem1}
$R'$ is Hamilton-connected.
\end{clm}

\begin{proof}
By contradiction, suppose $R'$ is not Hamilton-connected. From Theorem~\ref{thm9}, we can choose a longest path $Q = {q_1} {q_2}  \ldots  {q_g}, g \geq 2$, in $R'$, satisfying ${d_{R'}}({q_1}) + {d_{R'}}({q_g}) \leq |Q|=g $. For any $v\in V(R')$, since $r'\leq k-3$, we have ${N_{C}}({v}) \geq 4$. Let $X={N_{C}}({q_1}) \cap {N_{C}}({q_g})$ and $|X|=x$.

First, we prove that ${N_{C}}({q_1}) = {N_{C}}({q_g})$. Otherwise, without loss of generality assume that $4 \leq {d_{C}}({q_1}) \leq {d_{C}}({q_g})$. It is easy to prove that $t(Q)\geq 2$ and $x+1\leq t(Q)$. Since
$${N_{C}}(\{q_1,\ q_g\})\cup ({N_{C}}(\{q_1,\ q_g\}))^{+}\cup R' \subseteq V(G_{1}) ,$$
we have
\[\begin{array}{l}
n_{1} \geq \left| R' \right| + \left| C\right| \\
 \ \  \ \ \geq \left| R' \right|+2|{N_{C}}(\{q_1,\ q_g\})|+(t(Q)-2)(g-1)\\
 \ \  \ \ \geq g+2[{d_{C}}({q_1}) + {d_{C}}({q_g})]-2|{N_{C}}({q_1}) \cap {N_{C}}({q_g})|+(t(Q)-2)(g-1)\\
 \ \ \ \ \geq g+2(2k-g)-2x+(t(Q)-2)(g-1)\\
 \ \ \ \ \geq 4k-g-2(x+1)+2+(t(Q)-2)(g-1)\\
 \ \ \ \ \geq 4k-g-2t(Q)+2+(t(Q)-2)(g-1)\\
 \ \ \ \ \geq 3k+1+(t(Q)-2)(g-3).
\end{array}\]
Since $R'$ is not Hamilton-connected, we have $g\geq3$. This implies $(t(Q)-2)(g-3)\geq0$. Therefore, we have $n_{1} \geq 3k +1$, a contradiction.

From the above discussion, we have ${N_{C}}({q_1}) = {N_{C}}({q_g})=X$ and $t(Q)= x={d_{C}}({q_1})={d_{C}}({q_g})\geq k-\frac{g}2\geq\lceil\frac{k+3}2\rceil\geq4$. Then
\[\begin{array}{l}
n_{1} \geq \left| C \right| + \left| R' \right| \\
 \ \ \ \ \geq (t(Q)-2)g+2+t(Q)+r'\\
 \ \ \ \ \geq (x-2)g+2+x+g\\
 \ \ \ \ \geq (x-1)(g+1)+3\\
  \ \ \ \ \geq (k-\frac{g}2-1)(g+1)+3.
\end{array}\]

Since $f(g)=(k-\frac{g}2-1)(g+1)+3$ is a concave function of $g$, $3\leq g\leq k-3$, we have $f(3) = 4k-7 > 2k$ and $f(k-3)=\frac{k^{2}}2-\frac{k}2+2  > 2k $ when $k\geq 5$. Hence $f(g)> 2k$, a contradiction.
\end{proof}
For any $v\in V(R')$, since $2 \leq r'\leq k-3$, we have ${N_{C}}({v}) \geq k-r'+1\geq k-(k-3)+1\geq 4$. So $N_{C}(H)\geq k-r'+1$. Let $a \in V(R')$ and ${N_{C}}({a})=A$.

 \begin{clm}\label{lem3}
For any $A$-segment $C [c_{i}, c_{j}]$ satisfying $C [c_{i}, c_{j}] \cap \{h_{1},h_{2}\}=\emptyset$, we have $C [c_{i}, c_{j}] \cap N_{C}((V(R')-a))\neq \emptyset$.
\end{clm}

\begin{proof}
Let $N_{C}(V(R')-a)=S$. Suppose that there is an $A$-segment $C[c_{i}, c_{j}]$ satisfying $C[c_{i}, c_{j}] \cap (\{h_{1},h_{2}\}\cup S)=\emptyset$. Let $S=\left\{ {{c_{{r_1}}}, {c_{{r_2}}},  \ldots , {c_{{r_s}}}} \right\}$, where ${c_{{r_1}}}$ and ${c_{{r_s}}}$ are the closest vertices to $c_{j}$ and $c_{i}$ in $S$, respectively. Clearly, $|S|=s\geq k-r'+1\geq 4$.
Obviously, we have ${N_{C}}(c_{i}^{+}) \cap ( {R' \cup \left\{{h_1}, {h_2}, {c_{i}^{+}} \right\}} ) = \emptyset $.  And for any $C [c_{r_i}, c_{r_{i+1}}] $ satisfying $C [c_{r_i}, c_{r_{i+1}}] \cap \{h_{1},\ h_{2}\}=\emptyset$ , $i\in\{1,2,\ldots,s\}$, we have ${N_{C}}(c_{i}^{+}) \cap \{ c_{r_i+1},c_{r_i+2}\} = \emptyset $.
This implies \[\begin{array}{l}
d_{G_{1}}({c_{i}^{+}})\leq 2k -[ r' + 2(s-2)+3]  \ \ \ \ \\
 \ \ \ \ \ \ \ \ \ \ \    \leq 2k -[r' + 2(k-r'+1-2)+3]\\
 \ \ \ \ \ \ \ \ \ \ \    \leq r'-1\\
 \ \ \ \ \ \ \ \ \ \ \    \leq k-4
\end{array}\]
a contradiction.
\end{proof}
By Claim~\ref{lem3}, we have
\begin{equation}\label{eq6}
   \left| C \right| \geq |A|+(|A|-2)r'+2\geq (k-r'+1)+(k-r'+1-2)r'+2
\end{equation}
and  $n_{1}\geq \left| C \right| + \left| R' \right|\geq(k-r'+1)+(k-r'+1-2)r'+2+r'=(k-r')(r'+1)+3$.

Put $g(r')=(k-r')(r'+1)+3$. For $k\geq 5$, since $g(r')$ is a concave function of $r'$ with $g(2)= 3k-3> 2k$ and $g(k-3)=3k-3> 2k$. Hence $g(r')> 2k$, a contradiction.

$\bf Case \ 3. $ $|V(R')|\geq k-2. $

By the assumptions that $G$ is $2$-connected and $G-V(e_{1})-V(e_{2})$ is connected, we have that there exists $x{'} \in {N_{C}}(R_{1}')$, such that $x'^{-} \notin \{h_{1}, h_{2}\}$. It is clear that ${N_{G_{1}}}({x'^{-}}) \cap {R'} = \emptyset $, and at least two of $\{u, v, w, z, h_{1}, h_{2}\}$ cannot be adjacent to $x'^{-}$. It follows that \[d_{G_{1}}(x'^{-}) \leq 2k -(k-2) - 2-1 = k-1,\] a contradiction.

\end{proof}

Next, we utilize the Lemma 7 to prove the Theorem~\ref{thm3}. Let $G$  be a $2$-connected, $k$-regular graph on at most $2k-2$ vertices. In fact, it suffices to show that in the graph \( G \), $G-V(e_{1})-V(e_{2})$ is necessarily connected.

Assume to the contrary that $G-V(e_{1})-V(e_{2})$ is not connected. Now $G-V(e_{1})-V(e_{2})$ has at least two components, say $O_{1}$ and $O_{2}$. Let $H_{i}=G[V(O_{i})\cup\{V(e_{1}\cup e_{2})\}]$ for $i\in\{1, 2\}$, see Figure 3. Since all vertices in \( G \) have degree \( k \) and each vertex in \( H_i \) except those in \( V(e_1 \cup e_2) \) has its neighbors within \( H_i \), the number of vertices in \( H_i \) must be at least \( k + 1 \). Therefore, we have \[ 2k - 2 \geq n \geq 2(k + 1) - 4 = 2k - 2. \] This implies that \( n = 2k - 2 \) and \( |H_i| = k + 1 \).
Consequently, \( H_i = K_{k+1} \). For any \( v \in V(e_1 \cup e_2) \), we have \[
d_G(v)\ge d_{H_1}(v)+d_{H_2}(v)-d_{H_1\cap H_2}(v)=k+k-3=2k-3>k,
\] which contradicts the fact that \( G \) is a \( k \)-regular graph.

\begin{figure}[H]
  \centering
  \includegraphics[width=0.4\linewidth]{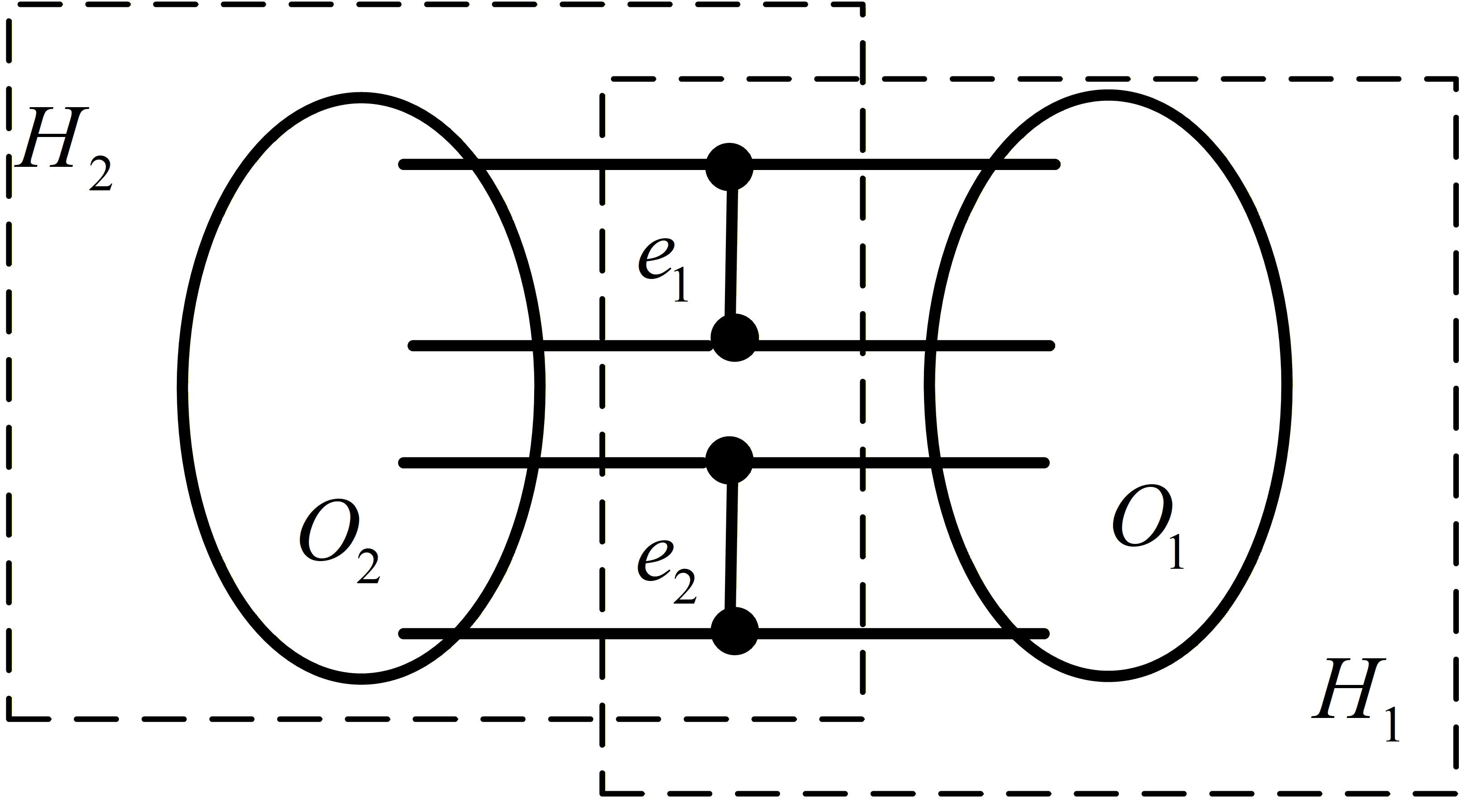}\\
  \caption{}
\end{figure}

Thus, we complete the proof of Theorem~\ref{thm3}.

\section{Acknowledgements}
This research was conducted during the first author's visiting period at Nihon University.

The author would like to thank Professor Kiyoshi Yoshimoto for his kind assistance, and also thank the Fund Support of the Overseas Joint Training Program of Taiyuan University of Technology.

\end{document}